\pdfoutput=1
\documentclass[11pt,reqno]{amsart}
\usepackage[T1]{fontenc}
\usepackage[letterpaper,textwidth=6.11in,textheight=9.06in,centering,headsep=16pt,headheight=14pt]{geometry}
\usepackage{amsmath,amssymb,amsthm,mathtools}
\usepackage{lmodern}
\usepackage[expansion=false]{microtype}
\usepackage{xcolor,xurl}
\definecolor{ink}{HTML}{184768}
\usepackage[colorlinks=true,linkcolor=ink,citecolor=ink,urlcolor=ink,
pdftitle={Additive torsion in the Grothendieck ring of varieties},pdfauthor={Enrique Becerra, Ernesto Lupercio}]{hyperref}
\newcommand{\Z}{\mathbb Z}
\newcommand{\Q}{\mathbb Q}
\newcommand{\C}{\mathbb C}
\newcommand{\F}{\mathbb F}
\newcommand{\PP}{\mathbf P}
\newcommand{\LL}{\mathbb L}
\newcommand{\OO}{\mathcal O}
\newcommand{\p}{\mathfrak p}
\newcommand{\q}{\mathfrak q}
\newcommand{\Gm}{\mathbf G_m}
\newcommand{\R}{R_{\mathrm{an}}}

\newcommand{\RC}{R_{\C}}
\newcommand{\Icp}{I_{\mathrm{pb}}^{\mathrm{cpt}}}
\newcommand{\AC}{\mathsf{AC}_{\mathcal R}}
\newcommand{\Pcal}{\mathcal P}
\newcommand{\Hf}{H_{\mathrm f}}
\newcommand{\MM}{\mathcal M}
\DeclareMathOperator{\Cl}{Cl}
\DeclareMathOperator{\cl}{cl}
\DeclareMathOperator{\Hom}{Hom}
\DeclareMathOperator{\Ind}{Ind}
\DeclareMathOperator{\Tr}{Tr}
\DeclareMathOperator{\Var}{Var}

\DeclareMathOperator{\gr}{gr}

\newtheorem{mainthm}{Theorem}

\newtheorem{theorem}{Theorem}[section]
\newtheorem{proposition}[theorem]{Proposition}
\newtheorem{lemma}[theorem]{Lemma}
\newtheorem{corollary}[theorem]{Corollary}
\theoremstyle{remark}
\newtheorem{remark}[theorem]{Remark}
\numberwithin{equation}{section}
\begin{document}
\title[Additive torsion in the Grothendieck ring of varieties]{Additive torsion in the Grothendieck ring of varieties}
\author{Enrique Becerra}
\address[E.~Becerra]{Departamento de Matem\'aticas, Centro de Investigaci\'on y de Estudios Avanzados del Instituto Polit\'ecnico Nacional (Cinvestav), Av.\ Instituto Polit\'ecnico Nacional 2508, San Pedro Zacatenco, Ciudad de M\'exico 07360, Mexico}
\author{Ernesto Lupercio}
\address[E.~Lupercio]{Departamento de Matem\'aticas, Centro de Investigaci\'on y de Estudios Avanzados del Instituto Polit\'ecnico Nacional (Cinvestav), Av.\ Instituto Polit\'ecnico Nacional 2508, San Pedro Zacatenco, Ciudad de M\'exico 07360, Mexico}
\email{lupercio@math.cinvestav.mx}
\thanks{Ernesto Lupercio's work was supported by the Simons Foundation under
grant SFI-MPS-T-Institutes-00007697 and by the Ministry of Education
and Science of the Republic of Bulgaria under grant
\mbox{DO1-239/10.12.2024}.}
\date{24 December 2026}
\begin{abstract}
Let $k$ be a field of characteristic zero and let $\LL$ be the class
of the affine line. We construct a square-zero ideal in the
Grothendieck ring of $k$-varieties with elements of every finite
additive order. For each $r\ge1$ we obtain
$|k|$ independent copies of each finite cyclic group in
$(\LL^r)/(\LL^{r+1})$. After inverting $\LL$ and completing for the
dimension filtration, the classes we construct and their Laurent
translates generate a direct sum of cyclic groups of the prescribed
orders.
The same results hold in the analytic scissors ring of the
non-K\"ahler barcode. In both rings $3$ and $-2$ are zero divisors
with sum one, so the zero divisors do not form an ideal. We apply a torsor relation of Ganz to translations
on an abelian surface. The resulting periodic sequence has
zero fourth difference. Its period gives an integer annihilator,
and an integral determinant gives the exact order.
\end{abstract}
\maketitle

\section{Introduction}\label{intro}
Suppose that $n[X]=n[Y]$ in the Grothendieck ring of varieties.
Can one cancel $n$? For every field of characteristic zero and every
$n>1$ there are examples in which $[X]-[Y]$ has order exactly $n$.

Write $R_k=K_0(\Var_k)$ and $\LL=[\mathbf A^1_k]$. The question
of additive torsion was raised on MathOverflow in 2015 \cite{D}
and appears in Lin, Shinder and Zimmermann
\cite[Question~1.2(c)]{LSZ} and Ganz \cite[Question~6.25]{G1}.
Over $\C$, Larsen and Lunts \cite[Proposition~2.7]{LL} identify
$R_{\C}/(\LL)$ with the free abelian group on stable birational
classes. As Litt observed in \cite{D}, every torsion class must
therefore lie in $(\LL)$. Already $(\LL)/(\LL^2)$ contains elements
of every finite order.

Here is an example of order three. Let $\OO$ be the maximal order of
$\Q(\sqrt{-23})$, let $I=\bigl(2,\tfrac{1+\sqrt{-23}}{2}\bigr)$, and
write $E_J=\C/J$. Then the class
\[
   P_{2,3}(\LL)\bigl([E_{\OO}\times E_I]-[E_{\OO}\times E_{I^2}]\bigr)
\]
has additive order exactly three in $R_{\C}$. Here $P_{2,3}\in\Z[t]$ is
the monic polynomial of degree $143$ given by \eqref{tor-eq}, and
$P_{2,3}(t)\equiv t\bmod t^2$. See Section~\ref{examples}.

\begin{mainthm}\label{main}
Let $k$ be a field of characteristic zero. For each integer $n\ge2$
there are classes $x_{n,\alpha}\in\LL R_k$, indexed by a set of
cardinality $|k|$, with the following properties.
\begin{enumerate}
\item Each $x_{n,\alpha}$ has additive order $n$. The ideal generated
by all the $x_{n,\alpha}$ has square zero.
\item For every $r\ge1$ the homomorphism
\[
 \bigoplus_{n\ge2}\ \bigoplus_{\alpha}\Z/n\Z
 \longrightarrow \LL^r R_k/\LL^{r+1}R_k,\qquad
 e_{n,\alpha}\longmapsto\LL^{r-1}x_{n,\alpha}
\]
is injective.
\item The homomorphism
\[
 \bigoplus_{n\ge2}\ \bigoplus_\alpha(\Z/n\Z)[t,t^{-1}]
 \longrightarrow \widehat{R_k[\LL^{-1}]},\qquad
 t^a e_{n,\alpha}\longmapsto\LL^a x_{n,\alpha}
\]
is injective. The hat denotes completion for the dimension filtration.
\end{enumerate}
\end{mainthm}

Every element is a difference $[X]-[Y]$, by disjoint union.
Part~(1) therefore answers the cancellation question. It also
gives units $1+x_{n,\alpha}$ of exact multiplicative order $n$.
The number of independent classes of each order in part~(2) is
as large as possible, since varieties over $k$ have finite descriptions.
For example, $\LL R_{\C}/\LL^2R_{\C}$ contains a direct sum of
continuum many copies of $\Z/2\Z$.

In the completion we can also take infinite sums. For each $n\ge2$,
Corollary~\ref{infinite} gives $|k|^{\aleph_0}$ independent copies
of the Laurent series module $(\Z/n\Z)((t^{-1}))$.

The homomorphism of part~(3) takes values in the image of
$R_k[\LL^{-1}]$, and the map from $R_k[\LL^{-1}]$ to its completion
factors through $R_k[\LL^{-1}][(\LL^r-1)^{-1}\mid r\ge1]$, the
Grothendieck ring of algebraic stacks with affine stabilizers
\cite{Ek}. Part~(3) therefore holds for these two rings as well, and
both contain elements of every finite additive order.

\subsection{Analytic scissors}
Over $\C$ we can also cut along closed definable analytic subspaces.
We use the ring $\R=K_0^{\rm sc}(\AC)$ of Katzarkov, Lee, Lupercio and
Meersseman \cite{KLLM}, for a fixed o-minimal expansion
$\mathcal R\supseteq\mathbb R_{\rm an}$. Let $\Icp$ be the ideal
generated by
\[
       [\PP(B)]-(1+\LL+\cdots+\LL^{c-1})[M]
\]
for holomorphic vector bundles $B$ of positive rank $c$ on smooth
compact complex manifolds $M$. Here $\LL=[\C]$.
The precise category and its compact presentation are recalled
in Section~\ref{analytic}.

\begin{mainthm}\label{anthm}
Let $S=\R$ or $\R/\Icp$. Under analytification the classes
$x_{n,\alpha}$ constructed in \eqref{finalclasses} for $k=\C$
satisfy \textup{(1)--(3)} of Theorem~\ref{main} with $S$
in place of $R_k$. In \textup{(3)} the subgroup of level $d$ is
generated by the images of $[X]\LL^{-b}$ with $b\ge0$ and
$\dim_{\C}X-b\le d$.
\end{mainthm}

The analytic assertion requires a little care. On a compact complex
manifold the Hodge filtration need not give a Hodge decomposition.
The filtration on the complexification of integral cohomology
modulo torsion suffices. Keeping the cohomological degrees separate
gives a ring homomorphism which extends to the dimension completion.
Multiplying the whole family by the class of a fixed nonempty
connected compact complex manifold preserves the three assertions
(Proposition~\ref{connected}). The completed barcode vanishes on the
classes $x_{n,\alpha}$. The degree-four coefficient of their
filtered realization has order exactly $n$
(Section~\ref{barcode-end}).

\subsection{Zero divisors}
Poonen \cite{P} constructed zero divisors from abelian varieties,
and Borisov \cite{Bo} showed that $\LL$ is a zero divisor over $\C$.
One can ask whether the zero divisors, including zero, form an
ideal. For analytic scissors this is the locality question of
\cite[Remark~24.2]{KLLM}.

\begin{mainthm}\label{notideal}
Let $R$ be any of the rings in Theorems~\ref{main} and~\ref{anthm}, its
localization at $\LL$, or the dimension completion of that localization.
The zero divisors of $R$, together with $0$, do not form an ideal.
Equivalently, the total quotient ring of $R$ is not local. It has a
maximal ideal of residue characteristic $p$ for every prime $p$.
\end{mainthm}
\begin{proof}
Let $Z(R)$ be the set of zero divisors, including $0$. The point
generates a copy of $\Z$ in $R$, since no positive integer annihilates
elements of all finite orders. For $n\ge2$ the integer $n$ kills an
element of order $n$, so
\[
                  Z(R)\cap\Z=\Z\setminus\{-1,1\}.
\]
In particular $3$ and $-2$ belong to $Z(R)$, and their sum $1$ does not.
An element $a/s$ of the total quotient ring is a unit exactly when
$a\notin Z(R)$. The nonunits therefore form an ideal exactly when $Z(R)$
does, which gives the second assertion. Localization at the regular
elements is injective, so a prime $p$ still kills a nonzero element and
is not a unit. Any maximal ideal containing $p$ contracts to $(p)$ in
$\Z$.
\end{proof}

\subsection{The order of a class}
Let $I$ be an ideal in the maximal order $\OO$ of an imaginary
quadratic field. Consider the surfaces
\[
                   A_j=(\C/\OO)\times(\C/I^j).
\]
Quotienting by a suitable group of translations replaces $j$ by
$j+1$. The conjugate choice gives $j-1$.

Ganz \cite{G2} obtained a relation for finite torsors from an
isomorphism of integral permutation modules. He applied it to
a product of two surfaces and constructed square-zero classes,
including series of infinite additive order in the dimension
completion. We apply the relation to two groups acting on one
surface. The four choices of signs give an integral polynomial
$P(t)\equiv t\bmod t^2$ for which the sequence
\[
                     j\longmapsto P(\LL)[A_{2j}]
\]
has fourth difference zero. The sequence is periodic.

If the ideal class $\cl(I)$ has order $12h$, a period is $6h$. Expanding the
period relation in first, second and third differences gives three
integer coefficients divisible by $h$. Divide these coefficients by
$h$ to obtain a class killed by $h$. A determinant in degree three
takes the first difference to $-2\cl(I)$ and the next two to zero.
It takes our class to $-12\cl(I)$, of order $h$.

For the integers $3$ and $-2$ over $\C$, two small examples suffice
(Section~\ref{examples}). To pass to other fields we use Ganz's
construction with an auxiliary elliptic curve to separate the
conjugates. In Section~\ref{product-proof} we give a second proof of
Theorem~\ref{main} directly from his product formula. It adds two
fixed elliptic factors to each surface in a given family. They
contribute free summands and leave the determinant unchanged.

The single-surface relation also determines the orders of some of
Ganz's own classes. His $x_i$ have infinite order in $R_k$ and
order three in the completion. His $y_i$ already have order three
in $R_k$ (Proposition~\ref{ganzorders}).

\subsection*{Relation to the preprints of Ganz}
The relation \eqref{tor-eq} and the isomorphism of permutation modules
behind it are due to Ganz \cite{G2}. Since \cite{G1} and \cite{G2} are
recent preprints which have not been refereed, we use them for
attribution only. Lemmas~\ref{permutation} and~\ref{twisted} and
Proposition~\ref{torsor} are proved here in full, and no other statement
of \cite{G1} or \cite{G2} enters our proofs. In particular
Section~\ref{finite-ganz}, which concerns classes introduced in
\cite{G2}, is self-contained.

\section{A relation for a finite torsor}\label{torsor-section}

We recall the argument of Ganz \cite[\S\S3--4]{G2}. We shall need
the relation over a single base and the coefficient of its linear term.
Throughout, varieties are reduced separated schemes of finite type over
a field $k$ of characteristic zero. The ring $R_k$ is generated additively
by their isomorphism classes, subject to
$[X]=[Z]+[X\setminus Z]$ for closed $Z\subset X$. Multiplication is
induced by the product over $k$.

For a prime $p$ write $D_p=(\F_p^2,+)$. Consider the two $D_p$-sets
\[
 X_p=D_p\amalg\{\text{$p$ fixed points}\},\qquad
 Y_p=\coprod_{\ell\subset\F_p^2\,\text{a line}} D_p/\ell .
\]
Both have $p(p+1)$ elements. Fix distinct primes $p,q$, put
$G=D_p\times D_q$, and form
\[
 S=(X_p\times X_q)\amalg(Y_p\times Y_q),\qquad
 T=(X_p\times Y_q)\amalg(Y_p\times X_q).
\]

\begin{lemma}[Ganz {\cite[Lemmas~3.2--3.3]{G2}}]\label{permutation}
There is an isomorphism of $\Z[G]$-modules
$\Z[S]\simeq\Z[T]$.
\end{lemma}
\begin{proof}
Order the $p+1$ lines. Map the basis vector of $x\in D_p$ to the
sum of the $p+1$ cosets $x+\ell$ in their respective summands.
Map the $p$ extra vectors to the orbit sums of the first $p$
summands. This gives an equivariant map
$f_p:\Z[X_p]\longrightarrow\Z[Y_p]$.

One can recover the original coordinates by counting lines through
a point. Write $a_x$ for the coordinates on $D_p$ and $b_\ell$ for
the extra coordinates, with $b_*=0$ for the last line. The image has
coordinates $y_{\ell,c}=\sum_{x\in c}a_x+b_\ell$, indexed by lines and
their cosets. Put $\sigma_\ell=\sum_c y_{\ell,c}$ and
$\sigma=\sum_\ell\sigma_\ell$. Then
\[
 p^2a_x=p\sum_\ell y_{\ell,x+\ell}-\sigma+\sigma_*,
 \qquad p^2 b_\ell=p(\sigma_\ell-\sigma_*).
\]
Indeed $\sigma_*=\sum_xa_x$, and for $x'\ne x$ there is exactly one line
$\ell$ with $x'\in x+\ell$.

Set $f=f_p$, $g=f_q$. The maps $f'=p^2f^{-1}$ and $g'=q^2g^{-1}$
are integral. Choose $u,v\in\Z$ with $up^2+vq^2=1$. Suppressing
identities on the other tensor factor, the maps from $\Z[S]$ to
$\Z[T]$ and back are given in the displayed orders of summands by
\[
 \begin{pmatrix}g&u f'\\ f&-v g'\end{pmatrix},\qquad
 \begin{pmatrix}v g'&u f'\\ f&-g\end{pmatrix}.
\]
The off-diagonal entries of each product vanish since the maps on
different factors commute. Both diagonal entries are the identity since $up^2+vq^2=1$.
\end{proof}

\noindent
A basis of the character lattice of $\Gm^S$ is indexed by $S$.
Consequently the lemma gives a $G$-equivariant isomorphism
$\Gm^S\simeq\Gm^T$ by Laurent monomials. This is where integrality
of the inverse is needed.

\subsection*{Twisted tori and their classes}
We now recall how the class of a twisted torus is computed. In the
next lemma $G$ may be any finite group. Let $B(G)$ be the Burnside
ring, freely generated as an abelian group by the transitive $G$-sets
up to isomorphism. For a subgroup $H\le G$ the mark $m_H:B(G)\to\Z$
sends a $G$-set $V$ to $|V^H|$.

For a finite \'etale $G$-torsor $U\to U/G$ of $k$-varieties write
$\rho_U:B(G)\to R_k$ for the additive map $[G/H]\mapsto[U/H]$.
Here $U/H=U\times^G(G/H)$ is finite \'etale over $U/G$.
On polynomials in $t$ we apply $m_H$ and $\rho_U$ to the coefficients,
and for $\rho_U$ we put $t=\LL$.

Let $\Omega$ be a finite $G$-set. The group $G$ permutes the
coordinates of the affine space $\mathbf A^\Omega$ and of the torus
$\Gm^\Omega$. When $U/G$ is a point, the classes of the twisted tori
$U\times^G\Gm^\Omega$ were computed by R\"okaeus \cite{Ro}. In general,
following \cite[\S4]{G2}, define $Q_\Omega^G\in B(G)[t]$ by
$Q_\varnothing^G=1$ and, recursively,
\[
 Q_\Omega^G=t^{|\Omega|}
   -\sum_{[J]\,,\,J\subsetneq\Omega}\Ind_{G_J}^{G}Q_J^{G_J}
 \quad (\Omega\ne\varnothing).
\]
The sum runs over orbits of proper subsets with setwise stabilizers
$G_J$. Induction takes a $G_J$-set $V$ to $G\times^{G_J}V$.

\begin{lemma}\label{twisted}
Let $U\to U/G$ be a finite \'etale $G$-torsor of $k$-varieties and let
$\Omega$ be a finite $G$-set. Then
\begin{enumerate}
\item $\rho_U(Q_\Omega^G)=[U\times^G\Gm^\Omega]$;
\item $m_H(Q_\Omega^G)=\prod_{O\in H\backslash\Omega}(t^{|O|}-1)$
for every subgroup $H\le G$.
\end{enumerate}
\end{lemma}
\begin{proof}
We argue by induction on $|\Omega|$, for all finite groups at once.
Both assertions are clear when $\Omega$ is empty.

(1) The twist $U\times^G\mathbf A^\Omega$ is, by descent, an algebraic
vector bundle over $U/G$, hence Zariski locally trivial. Its class is
$\LL^{|\Omega|}[U/G]$. Filter it by the number of nonzero coordinates.
In the layer with $j$ nonzero coordinates each support of size $j$
gives an open and closed piece before descent. The orbit of a support
$J$ descends to $U\times^{G_J}\Gm^J$ over $U/G_J$. For $J=\Omega$ this
is the twisted torus $U\times^G\Gm^\Omega$. For $J\ne\Omega$ its class
is known by induction, applied to the $G_J$-torsor $U\to U/G_J$. Now
for any $H\le G$, induction of $H$-sets followed by $\rho_U$ is the
map associated to the torsor $U\to U/H$. Adding the classes of the
pieces therefore gives
\[
 \LL^{|\Omega|}[U/G]=[U\times^G\Gm^\Omega]
          +\rho_U\bigl(t^{|\Omega|}-Q_\Omega^G\bigr),
\]
which is (1).

(2) Let $J$ be a proper subset of $\Omega$. The $H$-fixed cosets in
$G/G_J$ enumerate the $H$-stable translates of $J$, each once. The
contribution of a fixed coset to the mark of an induced set is the
mark of the corresponding conjugate of $H$ on the fibre. By induction
the term of the recursion belonging to $[J]$ therefore has mark
$\sum_{J'}\prod_{O\in H\backslash J'}(t^{|O|}-1)$, where $J'$ runs over
the $H$-stable translates of $J$. Summing over the orbits $[J]$ we find
\[
 m_H(Q_\Omega^G)=t^{|\Omega|}
   -\sum_{J'\subsetneq\Omega}\ \prod_{O\in H\backslash J'}(t^{|O|}-1),
\]
where $J'$ now runs over all proper $H$-stable subsets of $\Omega$.
The $H$-stable subsets are the unions of $H$-orbits. The same sum
taken over all of them, $\Omega$ included, is therefore
$\prod_{O\in H\backslash\Omega}(1+(t^{|O|}-1))=t^{|\Omega|}$.
This gives (2).
\end{proof}

We return to $G=D_p\times D_q$ and put $r=[S]-[T]$ in $B(G)$.

\begin{proposition}[Ganz {\cite[Prop.~4.3, \S4.4]{G2}}]\label{torsor}
For $\Omega\in\{S,T\}$ put
$W_\Omega(t)=\prod_{O\in G\backslash\Omega}(t^{|O|}-1)$. Then
\begin{equation}
 P_{p,q}(t)=\frac{W_T(t)-W_S(t)}{pq}\in\Z[t],
 \qquad P_{p,q}(\LL)\,\rho_U(r)=0                          \label{tor-eq}
\end{equation}
for every finite \'etale $G$-torsor $U\to U/G$ of $k$-varieties.
Moreover $P_{p,q}$ is monic of degree $2p(p+1)q(q+1)-1$, and
$P_{p,q}(t)\equiv t\bmod t^2$.
\end{proposition}
\begin{proof}
\emph{The marks of $r$.}
At the trivial group, a line and $D_p$ the marks of $[X_p]-[Y_p]$
are $0,0,p$. Indeed $|X_p|=|Y_p|$. A line $\ell$ fixes the $p$ extra
points of $X_p$ and the $p$ points of $D_p/\ell$, and nothing else.
The group $D_p$ fixes the $p$ extra points of $X_p$ and no point of
$Y_p$. Since $p\ne q$, every $H\le G$ is the product of its $p$- and
$q$-parts, and the fixed points of $H$ on a product are the products
of the fixed points. Now $r$ is the product of $[X_p]-[Y_p]$ and
$[X_q]-[Y_q]$. Thus $m_G(r)=pq$ and every proper mark of $r$ vanishes.

\smallskip
\noindent\emph{The identity $Q_T^G-Q_S^G=P_{p,q}\,r$.}
The mark matrix on transitive sets is triangular with nonzero diagonal
when subgroups are ordered by size. Hence $S,T$ restrict to isomorphic
sets for every proper $H$, and by Lemma~\ref{twisted}(2) the difference
$Q_T^G-Q_S^G$ has all proper marks zero. For the same reason the
common kernel of the proper marks over $\Q$ is one-dimensional. It is
spanned by $r$. The coefficients of $Q_T^G-Q_S^G$ are therefore
rational multiples of $r$, necessarily integral multiples since the
free orbit has coefficient one in $r$. Taking the $G$-mark and using
Lemma~\ref{twisted}(2) again identifies the multiplier. We obtain
$P_{p,q}\in\Z[t]$ and $Q_T^G-Q_S^G=P_{p,q}\,r$. In particular the
division by $pq$ takes place in the calculation of the polynomial,
before any evaluation in $R_k$.

\smallskip
\noindent\emph{The relation.}
Apply $\rho_U$. By Lemma~\ref{twisted}(1),
\[
 P_{p,q}(\LL)\,\rho_U(r)=[U\times^G\Gm^T]-[U\times^G\Gm^S].
\]
The isomorphism $\Gm^S\simeq\Gm^T$ given by Lemma~\ref{permutation} is
$G$-equivariant. It therefore identifies the two twisted tori, proving
\eqref{tor-eq}.

\smallskip
\noindent\emph{The shape of $P_{p,q}$.}
We have $|S|=|T|=2p(p+1)q(q+1)$, and both sets have $2(p+1)(q+1)$
orbits. Exactly $pq$ orbits are singletons in $S$ and none in $T$.
Since the number of orbits is even, $W_S\equiv1-pqt$ and
$W_T\equiv1\bmod t^2$. The terms of degree $|S|$ cancel, and the
coefficients in degree $|S|-1$ are $-pq$ and $0$, respectively.
\end{proof}

\section{The torsion relation on abelian surfaces}\label{surfaces}
Theorem~3.1 of \cite{G2} applies Proposition~\ref{torsor} to the
product of two torsors. We put both translation groups on one surface.
The quotients are again products of two elliptic curves. Their
isomorphism classes can be calculated in an ideal class group.

Let $K\subset\C$ be an imaginary quadratic field with maximal order $\OO$.
For a nonzero fractional ideal $J$ put $E_J=\C/J$ and $E=E_{\OO}$.
Fix $I$ with $\cl(I)$ of order $m\ge2$ in the ideal class group
$\Cl(\OO)$, written additively. Set
\[
 A_j=E\times E_{I^j},\qquad
 B_m=\Z[s]/(s^m-1),\qquad
 \Phi:B_m\longrightarrow\RC,\quad s^j\longmapsto[A_j].
\]
The rule defines an additive map since a principal change of lattice
gives an isomorphic elliptic curve. The variable $s$ acts on the indices in this formula.
We need no shift operator on $\RC$.

\subsection{The quotients}
Let $\p,\q$ be prime ideals above distinct split primes $p,q$
such that
\[
 \cl(\p^{-1})=\epsilon\cl(I),\qquad
 \cl(\q^{-1})=\delta\cl(I),\qquad \epsilon,\delta\in\{1,-1\}.
\]
At a split prime conjugation reverses the sign. Let $G$ act by
translations through $A_j[\p]\oplus A_j[\q]$, where $A_j[\p]$
denotes the common kernel of the elements of $\p$. For $\Lambda=\OO\oplus I^j$, a lift of a point killed by $\p$ belongs
to $K^2$ since $p\in\p$. The group of such points is
$\p^{-1}\Lambda/\Lambda\simeq(\OO/\p)^2\simeq\F_p^2$, as is seen
by localizing at $\p$. The same calculation at $\q$ gives a group
of order $q^2$ meeting the first only at the origin. The action is free and gives an algebraic
torsor over the quotient abelian variety.

If $H=H_p\times H_q$ with dimensions $d,e$ over the two residue
fields, then
\begin{equation}
 A_j/H\simeq A_{j+\epsilon d+\delta e}.       \label{shift}
\end{equation}
To see this, all subspaces are $\OO$-stable since the residue fields
are prime fields. The inverse image $\Lambda'$ of $H$ in $\C^2$ thus
contains $\Lambda$ with quotient
$(\OO/\p)^d\oplus(\OO/\q)^e$. Local elementary divisors give
$\det\Lambda'=I^j\p^{-d}\q^{-e}$ in the determinant line. By
the Steinitz classification the rank-two lattice is isomorphic to
$\OO\oplus I^{j+\epsilon d+\delta e}$. The isomorphism extends
complex linearly and induces an algebraic isomorphism of the
abelian varieties. This applies the calculation of
\cite[Lemmas~7.1--7.2]{G2} at both primes.

\subsection{The equation}
Put $B_{p,\epsilon}=(1-s^\epsilon)(1-ps^\epsilon)$. The free orbit,
the $p+1$ line quotients and the $p$ fixed points give respective
terms $1,-(p+1)s^\epsilon,ps^{2\epsilon}$. Using \eqref{shift} for both factors
of $[S]-[T]$ in \eqref{tor-eq} gives
\begin{equation}
  P_{p,q}(\LL)\,\Phi\bigl(u B_{p,\epsilon}B_{q,\delta}\bigr)=0
                  \qquad (u\in B_m).                                \label{difference}
\end{equation}
For $u=s^j$ each pair of stabilizers gives a single quotient of $A_j$
with the product of the two signed multiplicities. Add these identities
over $j$ to obtain the formula for any $u$. Multiplication here takes
place in $B_m$ before applying the additive map $\Phi$.

All the data used thus far for fixed $I,p,q$ can be defined over
a single finite Galois extension $F/\Q$ in $\C$. Indeed elliptic
curves with complex multiplication have algebraic $j$-invariant.
Their homomorphisms over $\C$ are defined over $\overline{\Q}$
by rigidity, and their torsion points are algebraic by finiteness of
the torsion schemes. There are only finitely many
quotients and isomorphisms to consider, since $j$ is taken modulo $m$.
Enlarge $F$ to include their fields of definition and the coordinates
of the translating points, so the two groups are constant. We do this
for both prime ideals above $p$ and both above $q$, so that all four
choices of signs are available over $F$. This is
the field-of-definition argument of \cite[Lemma~7.3]{G2}. The proof
of \eqref{difference} now works in $R_F$ with the same notation.

\subsection{A fourth difference}
Ganz uses both primes over a split rational prime in a class group
of order three \cite[\S8]{G2}. For arbitrary $m$, a translate of
one of the two relations suffices to eliminate $p$.

\begin{lemma}\label{fourth}
For $w=s^2-1$ and every $u\in B_m$ one has
\[
              P_{p,q}(\LL)\Phi(uw^4)=0\quad\text{in } R_F .
\]
\end{lemma}
\begin{proof}
The identity
\[
 B_{p,+}+s^3 B_{p,-}
 =(1-s)\bigl((1-ps)-s^2(1-ps^{-1})\bigr)
 =(1-s)(1-s^2)
\]
holds for every $p$. Multiply it by the corresponding identity for
$q$ and then by $(1+s)^2$. The right hand side is $w^4$.
The four terms on the left give zero by \eqref{difference} because
the choices of the two prime ideals are independent.
\end{proof}

\subsection{An integral multiple}
Let $h\ge2$. We shall construct an element of order $h$. Choose
$K,I$ with $m=12h$ by Yamamoto's theorem \cite[Part~I, Theorem~1(a)]{Y}.
Choose two distinct split primes $p,q$ with prime ideals in the inverse
class of $I$. Chebotarev applied to the Hilbert class field supplies
infinitely many such prime ideals. We may discard the ramified primes,
and inert rational primes give principal ideals.

Set $N=6h$. In $B_{12h}$ we have $(1+w)^N=1$. The first three terms
after the constant in the binomial expansion can all be divided by
$h$ over the integers. Put
\begin{equation}\label{binom}
 z_h=6w+3(6h-1)w^2+(6h-1)(6h-2)w^3,\qquad
 Y_h=P_{p,q}(\LL)\Phi(z_h).
\end{equation}
Then
\[
 h z_h=\sum_{r=1}^3\binom Nr w^r=-\sum_{r=4}^{N}\binom Nr w^r.
\]
Lemma~\ref{fourth} gives $hY_h=0$ in $R_F$. All divisions were
made in the binomial coefficients. Since $w'(1)=2$, we have
$z_h'(1)=12$ modulo $12h$. We shall recover this residue from
$Y_h$ itself.

\section{An integral determinant}\label{determinant}

Write $\Hf^r(X)=H^r(X,\Z)/\mathrm{torsion}$ for a smooth projective
complex variety $X$. It carries the Hodge filtration $F^\bullet$ on
its complexification. Let $V$ be a free integral Hodge structure of
weight $b$ with an action of $\OO$ by Hodge endomorphisms, such that
every nonzero element acts invertibly over $\Q$. We will use $b=1,2$.
For any integer $i$ set
\begin{align}
 M_{V,i}(X)
 &=\{f\in\Hom_{\Z}(V,\Hf^{b+2i}(X))\mid
          f_{\C}(F^a V_{\C})\subset F^{a+i}\text{ for all }a\},\label{hom}\\
 d_{V,i}(X)&=\cl\bigl(\det_{\OO} M_{V,i}(X)\bigr)\ \in\Cl(\OO).
 \label{det}
\end{align}
Cohomology in negative degree is zero. The action on $M_{V,i}$ is
by precomposition. This module is finitely generated, being a
subgroup of a finite free abelian group. It is torsion-free over
$\OO$ by the hypothesis on $V$, hence projective. The determinant
in rank zero is $\OO$.

We use direct sums of integral Hodge structures, following Efimov
\cite[\S3]{E} and the determinant construction of
Ganz \cite[\S\S10--11]{G2}. A short exact sequence of lattices with
filtrations would not in general suffice for this argument.

\begin{proposition}\label{realization}
The formula \eqref{det} defines an additive map
$d_{V,i}:\RC\to\Cl(\OO)$ satisfying
\begin{equation}\label{shift-real}
                  d_{V,i}(\LL x)=d_{V,i-1}(x).
\end{equation}
\end{proposition}
\begin{proof}
We give the splittings explicitly for later use. Let
$f:\widetilde X\to X$ be the blow-up along a smooth centre $Z$ of
codimension $c\ge2$. Write $j:D\hookrightarrow\widetilde X$ and
$\pi:D\to Z$ for the exceptional divisor and its projection, and
$\xi=c_1(\OO_D(1))$. In degree $r$ the integral decompositions are
\begin{align}
 H^r(\widetilde X)&= f^*H^r(X)\oplus
 \bigoplus_{\ell=1}^{c-1} j_*\bigl(\xi^{\ell-1}\pi^*H^{r-2\ell}(Z)\bigr),
 \label{blow}\\
 H^r(D)&=\pi^*H^r(Z)\oplus
 \bigoplus_{\ell=1}^{c-1}\xi^\ell\pi^*H^{r-2\ell}(Z).
 \label{proj}
\end{align}
The second is Leray--Hirsch. The first is the blow-up formula; see
also \cite[Theorem~7.31]{V}. We recall why it holds over $\Z$.
Since $f$ has degree one, $f_*f^*=1$, so $f^*$ is injective.
Restriction to $D$ and $j^*j_*=-\xi\smile(-)$ identify the proposed
exceptional summands with the last summands of \eqref{proj}, up to
sign. Hence the sum in \eqref{blow} is direct, and every class on
$\widetilde X$ differs by exceptional terms from a class restricting
to some $\pi^*a$ on $D$. Such a class comes from $X$. Indeed the map
of pairs $(\widetilde X,D)\to(X,Z)$ induces an isomorphism on relative
cohomology, by collapsing the two closed subsets. In the long exact
sequences the boundary of $a$ must therefore vanish, so $a$ extends to
a class on $X$. Subtract the pullback of this extension. The difference
restricts to zero on $D$. It lifts to relative cohomology, so it too
is a pullback.

These arguments give direct sums over $\Z$, including the torsion
subgroups. On passing to free quotients, the $\ell$th summand in both formulas
has Hodge bidegrees shifted by $(\ell,\ell)$. The decompositions are
integral, and the maps with these shifts are morphisms of pure Hodge
structures. Thus \eqref{hom} adds the identical exceptional modules
on both sides. Determinants of direct sums multiply. This gives
$d_{V,i}(\widetilde X)-d_{V,i}(D)=d_{V,i}(X)-d_{V,i}(Z)$.
When the centre is a divisor, $\widetilde X=X$ and $D=Z$, and there is
nothing to prove. We can treat the components of the centre separately.
Additivity under disjoint union and Bittner's presentation
\cite[Theorem~3.1]{B} give the asserted map. The same calculation for
$X\times\PP^1$ gives \eqref{shift-real} since $\LL=[\PP^1]-1$.
\end{proof}

\subsection{The coefficient of the first difference}
Take $V=H^1(E,\Z)$ with the action $\alpha\mapsto[\alpha]^*$.
For any fractional ideal $J$ we have
\begin{equation}\label{invlattice}
                M_{V,0}(E_J)\simeq \Hom(E_J,E)=J^{-1},
\end{equation}
where the middle group consists of homomorphisms of elliptic curves.
Indeed the dual map on homology is a lattice map $J\to\OO$.
Preservation of the holomorphic line means its real extension is
complex linear. It is multiplication by a number $\lambda$ with
$\lambda J\subseteq\OO$. Precomposition on cohomology acts on
$\lambda$ by ordinary multiplication.

Consequently $M_{V,0}(A_j)\simeq\OO\oplus I^{-j}$. For $i<0$ the cohomological degree $1+2i$ is negative.
By the shift formula, the congruence $P_{p,q}\equiv t\bmod t^2$ gives,
for $u\in B_m$,
\begin{equation}\label{derivative}
 d_{V,1}\bigl(P_{p,q}(\LL)\Phi(u)\bigr)=-u'(1)\cl(I).
\end{equation}
Here and below we take complex base change when using these maps.
Differentiating two representatives changes the derivative by a
multiple of $m$. For $z_h$ the right side is $-12\cl(I)$, of exact
order $h$. Together with \eqref{binom} this proves the following.

\begin{corollary}\label{exact}
The class $Y_h$ has order $h$ over $F$ and over $\C$.
For every $r\ge1$, the image of $\LL^{r-1}Y_h$ in
$\LL^r\RC/\LL^{r+1}\RC$ has order $h$.
\end{corollary}
\begin{proof}
For the last assertion use $d_{V,r}$, which takes the same value on
$\LL^{r-1}Y_h$ and vanishes on $\LL^{r+1}\RC$ by \eqref{shift-real}.
\end{proof}

\subsection{Two small examples}\label{examples}
The conclusion about zero divisors over $\C$ needs only the
discriminants $-23$ and $-39$. Here we take $V=H^1(E,\Z)$ for the
field in question.

Both examples use split primes. Conjugating one prime ideal at a
time makes all four signs available. Take $u=1$ in \eqref{difference} and subtract
the equation for $(-,+)$ from the equation for $(+,-)$. The elementary identity
\begin{equation}
 B_{p,+}B_{q,-}-B_{p,-}B_{q,+}
       =(q-p)(2-s-s^{-1})(s-s^{-1})                               \label{opposite}
\end{equation}
follows by factoring out $(1-s)(1-s^{-1})$. Each example uses its
own field and its own surfaces $A_j$. In both cases the prime ideals
above $2$ and $q$ represent $\cl(I)$ and $-\cl(I)$ in pairs.

\subsubsection{Order three}
Let $\omega=(1+\sqrt{-23})/2$, $\OO=\Z[\omega]$,
$I=(2,\omega)$ and $J=(3,\omega-1)$. Then $\omega^2-\omega+6=0$.
The roots $0,1$ are distinct at both primes, and
\[
                    (\omega)=I\overline J,\qquad
                    (\omega-2)=I^3.
\]
For the first equality, the element belongs to both factors and
has norm $6$. For the second, its norm is $8$ and it does not lie
in $\overline I=(2,\omega-1)$. The norm
$x^2+xy+6y^2$ never equals $2$. Hence $\cl(I)=\cl(J)$ has order three.
For $(p,q)=(2,3)$ and $s^3=1$, the right hand side of \eqref{opposite} is
$3(s-s^2)$. Therefore
\[
 x_3=P_{2,3}(\LL)([A_1]-[A_2]),\qquad
 3x_3=0,\qquad d_{V,1}(x_3)=\cl(I)\ne0.
\]

\subsubsection{Order two}
Let $\omega=(1+\sqrt{-39})/2$, $\OO=\Z[\omega]$,
$I=(2,\omega)$ and $J=(5,\omega)$. Now $\omega^2-\omega+10=0$,
with roots $0,1$ at $2$ and $5$. Here
\[
                      (\omega)=IJ,\qquad (2+\omega)=I^4.
\]
The norms are $10$ and $16$, and $2+\omega\notin\overline I$.
The only solutions of $x^2+xy+10y^2=4$ give the elements $\pm2$.
Since $(2)=I\overline I\ne I^2$, the class of $I$ has order four.
The class of $J$ is its inverse. At $(p,q)=(2,5)$ and $s^4=1$,
the right hand side of \eqref{opposite} is $6(s-s^3)$. Hence
\[
 x_2=3P_{2,5}(\LL)([A_1]-[A_3]),\qquad
 2x_2=0,\qquad d_{V,1}(x_2)=6\cl(I)\ne0.
\]

The first example uses the field and prime classes of
\cite[\S8]{G2}. In the second, multiplication by $3$ eliminates the
odd factor in $6$ and fixes the nonzero class $2\cl(I)$.
Equation~\eqref{derivative} proves that both orders are exact even
modulo $\LL^2$. On the subgroup $\langle x_2,x_3\rangle\simeq\Z/6\Z$,
multiplication by $3$ fixes $x_2$ and kills $x_3$, whereas
multiplication by $-2$ fixes $x_3$ and kills $x_2$.

\section{Separating the conjugates}\label{conjugates}

The construction of $Y_h$ takes place over a number field $F$.
Viewing an $F$-variety as a $\Q$-variety adds its conjugates after
extension to $\C$. Even the two classes of conjugate ideals can
cancel in the determinant. Following Ganz \cite[\S\S9--12]{G2},
we multiply by an elliptic curve before taking this sum. We give a
linear algebra argument for the separation of the summands.

For an elliptic curve $C$ without complex multiplication put
\[
 U=H^1(E,\Z),\qquad W_C=H^1(C,\Z),\qquad V_C=U\otimes W_C.
\]
The order $\OO$ acts on the first factor. We shall use
$d_{V_C,i}$ in cohomological degree $2+2i$.

\begin{lemma}\label{separation}
Let $A'$ be a product of CM elliptic curves, and let $C'$ be a
non-CM elliptic curve. If $C'$ is not isogenous to $C$, then
\[
                    M_{V_C,0}(A'\times C')=0 .
\]
For $A'=E^a\times A_j$ with $a\ge0$ and $C'=C$ the module is
$\OO^{a+1}\oplus I^{-j}$. Moreover $d_{V_C,i}=0$ on $\RC$ for $i<0$.
\end{lemma}

\begin{proof}
Let $g$ be a rational map from $U_{\Q}\otimes W_{C,\Q}$ to
$H^2(A'\times C',\Q)$ whose complexification preserves the Hodge
filtrations. A rational map preserving the filtration between
pure Hodge structures of equal weight preserves the bidegrees. We show
that $g$ has no component in $H^2(A',\Q)$ or in $H^2(C',\Q)$, and that
its remaining component lies in a tensor product of two spaces of
Hodge maps. The point is that any other component would make a Hodge
line of $W_C$ algebraic of degree at most two in a rational basis,
and this forces complex multiplication.

\smallskip
\noindent\emph{The decomposition.}
The K\"unneth summands of $H^2(A'\times C',\Q)$ are $H^2(A',\Q)$,
$H^2(C',\Q)$ and
\[
                 H^1(A',\Q)\otimes H^1(C',\Q).
\]
Split $U$ and each first cohomology with complex multiplication into
their two eigenspaces over $\overline{\Q}$. These are the two Hodge
lines, permuted by the absolute Galois group of $\Q$. The exterior
square of a sum of these spaces splits into lines of pure type with
the same permutation property. The Tate line $H^2(C',\Q)$ is rational.
All the projectors used here are algebraic matrices in rational Betti
bases. They act as the identity on the non-CM factors.

\smallskip
\noindent\emph{No block has rank one.}
In these decompositions, a block of $g$ goes from one
eigenline tensored with $W_C$ to a target line, or to a target
eigenline tensored with $W_{C'}$. The block matrices have algebraic
entries in algebraic bases. Suppose that a block has rank one. It must
kill one of the two Hodge lines of $W_C$, since the two source types
are distinct and the block preserves types. Conjugating the matrix of
the block conjugates just the projectors and the algebraic choices of
bases, since $g$ itself is rational. The result is again a rank-one
block of $g$. Its kernel, viewed in $W_C\otimes\C$, is again one of
the two Hodge lines of $W_C$. In particular the original kernel is an
algebraic line with at most two conjugates. In a rational basis its
slope is a nonreal number of degree at most two. This would give
complex multiplication on $C$, a contradiction. The argument requires
no Galois action on periods.

\smallskip
\noindent\emph{The surviving blocks.}
A block to a target line has rank at most one, so it vanishes. A block
between differently typed eigenlines has rank at most one as well,
since at most one of the two source types occurs in the target. It
vanishes too. For the cross term the map therefore lies in
\[
 \Hom_{\rm HS}(U_{\Q},H^1(A',\Q))\otimes_{\Q}
 \Hom_{\rm HS}(W_{C,\Q},W_{C',\Q}).
\]
Indeed the only possible blocks match the types in the first factors
and therefore also in the second factors. Contracting on either
factor with rational linear functionals gives Hodge maps on the
other, proving the displayed inclusion over $\Q$.

\smallskip
\noindent\emph{Integral statements.}
The second Hom group vanishes for nonisogenous curves and equals
$\Q\,\mathrm{id}$ when $C'=C$. In the latter case a map
$f\otimes\mathrm{id}$ preserves the integral lattices exactly when
$f$ does, as one sees by using a basis of $W_C$. Integral K\"unneth
has no torsion terms here. Formula~\eqref{invlattice} now gives the
asserted module for $E^a\times A_j$. For $i=-1$ the target is a
sum of copies of $H^0(\mathrm{pt},\Z)(-1)=\Z(-1)$. This case is already
excluded, since a block to a Tate line vanishes. Smaller indices give
zero target.
\end{proof}

\subsection{The two degrees}
The first coefficient suffices for the powers of $\LL$ in
Theorem~\ref{main}. When we add infinitely many classes multiplied
by negative powers of $\LL$, cohomology in higher degrees enters
the same coefficient. We compute all the coefficients now.

For fixed $E$ and $C$ put
\[
 D_C(x)=\sum_i d_{V_C,i}(x)t^i\in\Cl(\OO)[t],\qquad x\in\RC.
\]
The target is the group of polynomials with coefficients in the
abelian group $\Cl(\OO)$. It is a $\Z[t]$-module, and
$D_C(\LL x)=tD_C(x)$ by \eqref{shift-real}.
Each sum is finite by the dimension bound on cohomology.

Take $A'$ and $C'$ as in Lemma~\ref{separation}, with $A'$ a
product of two elliptic curves, and put $X=A'\times C'$.
As in Ganz's calculation \cite[proof of Theorem~12.1]{G2}, integral
K\"unneth gives isomorphisms of Hodge lattices
\[
           H^4(X,\Z)(1)\simeq H^2(X,\Z),\qquad
           H^6(X,\Z)(2)\simeq\Z(-1).
\]
Indeed each pair of degree-one factors in $H^2$ occurs again in
$H^4$, tensored with the top class of the third curve. The other
three summands in each of the two groups, after the indicated twist,
are Tate lines. The cohomology of the curves is torsion-free.
By Lemma~\ref{separation} and the exclusion of Tate lines,
\begin{equation}\label{two-degrees}
 \begin{aligned}
 D_C([A'\times C'])&=0 &&\text{if $C'$ is not isogenous to $C$},\\
 D_C([A_j\times C])&=-j(1+t)\cl(I).
 \end{aligned}
\end{equation}

\subsection{Transfer}
For a finite extension $F'/F_0$ write
$\Tr_{F'/F_0}:R_{F'}\to R_{F_0}$ for the additive map obtained by
composing the structure morphism with $\operatorname{Spec}F'\to
\operatorname{Spec}F_0$. It commutes with multiplication by $\LL$.
For an embedding $F_0\hookrightarrow\C$, complex base change gives
\begin{equation}\label{transfer}
          (\Tr_{F'/F_0} z)_{\C}
                  =\sum_{\sigma:F'\hookrightarrow\C\ \mathrm{over}\ F_0} z^\sigma .
\end{equation}
This follows by decomposing $F'\otimes_{F_0}\C$. We shall use the
transfer only additively, as in \cite[Lemma~9.1]{G2}.

For each $h$ fix a field $F_h=F$ as in Section~\ref{surfaces} and
the chosen complex embedding. Let $F_0$ be $\Q$ or $\Q(\theta)$ with
$\theta$ transcendental and put $F'=F_h F_0$, taking the constant
extension in the second case. Suppose $C/F'$ has pairwise
nonisogenous conjugates without complex multiplication, after a
chosen embedding of $F_0$ in $\C$. Form
\[
           Z=\Tr_{F'/F_0}\bigl(Y_h[C]\bigr)\in\LL R_{F_0}.
\]
Here $Y_h$ has been extended to $F'$. We have $h Z=0$. Denote the
complex curve belonging to the original embedding of $F_h$ by $C_0$.
Every conjugate of a CM elliptic curve has complex multiplication.
By \eqref{two-degrees}, only the term belonging to the chosen
embedding contributes to $D_{C_0}$. Write $P_h=P_{p,q}$ for the
polynomial belonging to our choice of primes for $h$. Applying
\eqref{two-degrees} to the coefficients of $z_h$ gives
\begin{equation}\label{whole}
       D_{C_0}(Z_{\C})=-12(1+t)P_h(t)\cl(I).
\end{equation}
This is the calculation of \cite[Theorem~12.1 and Proposition~12.3]{G2}
with $z_h'(1)=12$. The coefficients of the lowest and the highest
powers of $t$ are both $-12\cl(I)$, of order $h$. In particular, for
every $r\ge1$,
\begin{equation}\label{readout}
 d_{V_{C_0},r}(\LL^{r-1}Z_{\C})=-12\cl(I),\qquad
 d_{V_{C_0},r}(\LL^{r+1}\RC)=0 .
\end{equation}
For a second transfer all of whose auxiliary conjugates are
nonisogenous to $C_0$, the entire polynomial $D_{C_0}$ is zero.
The CM fields of the two constructions may be different.

\section{Torsion over a field of characteristic zero}\label{general}

\subsection{Choosing the auxiliary curves}
We give the construction for a family indexed by pairs $(h,\alpha)$
with $h\ge2$ and $\alpha$ in a set of cardinality $|k|$. We need
the conjugates of all the auxiliary curves to be pairwise nonisogenous.

We use two elementary facts about elliptic curves. A CM $j$-invariant
is an algebraic integer. Also, for a valuation nonnegative on $\Z$,
isogenous elliptic curves have $j$-invariants which are either both
integral or both nonintegral at that valuation. For the latter fact,
factor an isogeny into isogenies of prime degree over an algebraic
closure and use the classical modular polynomial, which is monic
over $\Z$ in each variable \cite[Chapters~I--II]{Sil}. Thus a single
pole can distinguish one curve from all the others.

If $k$ is countable, use $F_0=\Q$ and enumerate the pairs. For each
pair choose a fresh rational prime $\ell$ splitting completely in
$F_h$, and a prime $\mathfrak l$ above it. Choose $a\in\OO_{F_h}$
congruent to $1$ at $\mathfrak l$ and to $0$ at all the other primes
above $\ell$. Take an elliptic curve with $j=a/\ell$.
This number has a pole at exactly $\mathfrak l$. Complete splitting
and the Galois property give distinct poles for the conjugates.
Primes for different pairs are distinct, and these distinctions are
unchanged in a common overfield. This is the construction of
\cite[Lemma~9.2]{G2}.

If $k$ is uncountable, choose an algebraically independent family
$\theta_{h,\alpha}\in k$ indexed by all the pairs. This is possible since
$\operatorname{trdeg}_{\Q} k=|k|$. For a fixed pair write
$\theta=\theta_{h,\alpha}$, take $F_0=\Q(\theta)$ and choose a primitive element
$b$ of $F_h/\Q$. Over $F_h(\theta)$ choose an elliptic curve with
\[
                            j=\frac1{\theta-b}.
\]
The conjugates have poles on the distinct divisors $\theta=\sigma b$.
For different pairs the variables are independent. These valuations
on the rational function field over $\overline{\Q}$ distinguish
the curves for every embedding of any finite set of these variables
as algebraically independent complex numbers. The $j$-invariants
are transcendental, so the curves have no complex multiplication.
In both constructions an elliptic curve over the indicated field
with the prescribed $j$ exists by the Weierstrass formula.

For each pair form the transfer over its own $F_0$ and then extend
scalars to $k$. Denote the resulting class by $Z_{h,\alpha}$.
After complex base change each embedding in \eqref{transfer} occurs
once. Extending the product to a larger finite extension before
transfer would repeat each summand in that formula as many times
as the extra degree.

\subsection{Independence}
We prove that for every $r\ge1$ the homomorphism
\begin{equation}\label{graded}
 \bigoplus_{h\ge2}\bigoplus_\alpha \Z/h\Z
 \longrightarrow \LL^r R_k/\LL^{r+1}R_k,\qquad
 e_{h,\alpha}\longmapsto \LL^{r-1}Z_{h,\alpha}
\end{equation}
is injective. For $k\subset\C$ this follows from \eqref{readout}
by applying the invariant for one pair at a time. For arbitrary $k$
a proposed relation involves finitely many coefficients and an
equality in $R_k$ with some $\LL^{r+1}v$, $v\in R_k$. It descends to
a finitely generated field over $\Q$ contained in $k$ and containing
the finitely many parameters in use. Indeed the equality is a finite
sum of scissors relations and isomorphisms. The varieties, closed
immersions, maps and their inverses are all given by finite data
\cite[\S8]{EGA}, as in \cite[Lemma~14.1]{G2}. Embed this field in $\C$. Independence of the parameters is
preserved, so the same calculation applies.

In particular the map from $\bigoplus_{h,\alpha}(\Z/h\Z)[t]$
sending $t^a e_{h,\alpha}$ to $\LL^a Z_{h,\alpha}$ is injective.
For a nonzero sum take the smallest exponent $a$ with a nonzero
coefficient. Its image in \eqref{graded} for $r=a+1$ is nonzero.
For $s\ge2$ the same argument gives an injection
\[
 \bigoplus_{h,\alpha}(\Z/h\Z)[t]/(t^{s-1})
       \longrightarrow \LL R_k/\LL^s R_k .
\]

\subsection{A square-zero ideal}
For any commutative ring $R$ put $R[d]=\{x\in R:dx=0\}$ and
\[
                          J(R)=\sum_{n\ge2} n R[n^2].
\]
This is an ideal of square zero. Indeed if $n^2x=m^2y=0$, then
$\gcd(n,m)^2$ kills $xy$, and this integer divides $nm$.
Take
\begin{equation}\label{finalclasses}
                      x_{n,\alpha}=n Z_{n^2,\alpha}.
\end{equation}
Multiplication by $n$ embeds $\Z/n\Z$ into $\Z/n^2\Z$.
Consequently the independence just proved holds for the $x_{n,\alpha}$
with orders $n$, and all their products vanish.
This proves parts~(1) and~(2) of Theorem~\ref{main}.

\subsection{Localization and dimension completion}\label{completion}
Put $\MM_k=R_k[\LL^{-1}]$. For $d\in\Z$ let $F_{\le d}\MM_k$ be the
additive subgroup generated by $[X]\LL^{-b}$ with $b\ge0$ and
$\dim X-b\le d$. The dimension completion is the inverse limit
\[
       \widehat{\MM}_k=\varprojlim_{j\to\infty}
                   \MM_k/F_{\le -j}\MM_k
\]
of additive groups. The product extends continuously. Indeed
$F_{\le d}F_{\le e}\subseteq F_{\le d+e}$ and every Cauchy sequence
has virtual dimension bounded above, by comparison with one late term.

Over $\C$ fix one of the auxiliary curves $C$ and put $d_i=d_{V_C,i}$.
The shift formula extends $d_i$ to the localization by
\[
               d_i(x\LL^{-b})=d_{i+b}(x).
\]
Two representatives agree after clearing denominators and multiplying
by a further power of $\LL$. Apply \eqref{shift-real} to this equality
to see that the rule is well defined. A variety $X$ is a linear
combination of smooth projective varieties of dimension at most
$\dim X$ in $\RC$, by stratification, compactification, resolution
and induction on dimension. If $\dim X-b\le i$, the degree $2+2(i+b)$
exceeds $2\dim X$. Consequently
\begin{equation}\label{continuous}
                 d_i(F_{\le i}\MM_{\C})=0.
\end{equation}
This proves continuity with discrete target, as in \cite[\S11]{G2}.
The coefficient maps together give
\[
 D_C:\widehat{\MM}_{\C}\longrightarrow\Cl(\OO)((t^{-1})).
\]
Here and below exponents of $t$ are bounded above. The bound follows
from \eqref{continuous} and boundedness of a Cauchy sequence.

\begin{proof}[Conclusion of the proof of Theorem~\ref{main}]
Consider a finite Laurent sum of the $Z_{h,\alpha}$ with coefficients
taken modulo $h$. Take its least exponent $a$ with a nonzero coefficient,
say at $(h,\alpha)$. We show that the sum does not belong to
$F_{\le a+1}\MM_k$.

Otherwise write the sum as a finite combination of generators of that
subgroup. Clear denominators, allowing the extra power of $\LL$ in the
definition of localization. Descend the resulting equality in $R_k$
to a finitely generated field as in \eqref{graded} and embed that field
in $\C$. This preserves the dimension bounds. Choose $C$ for the
specified pair and the original embedding of $F_h$ in \eqref{transfer}.
By \eqref{continuous} the value of $d_{a+1}$ on the sum must be zero.

Each $Z_{h,\alpha}$ is a multiple of $\LL$, so its polynomial $D_C$
has no constant term. Terms of exponent greater than $a$ contribute
nothing to $d_{a+1}$. By \eqref{readout} the chosen coefficient
multiplies an element of order $h$, and the other pairs contribute
zero. This is a contradiction.

An element in the kernel of completion belongs to every filtration
subgroup. We have proved injectivity after completion for the
$Z_{h,\alpha}$. Substitution of \eqref{finalclasses} proves part~(3).
\end{proof}

\subsection{Infinite sums}
A Laurent series in $t^{-1}$ may have no least exponent.
We now use the highest coefficient in \eqref{whole}.

\begin{corollary}\label{infinite}
Write $\mathcal W$ for the set of infinite words in an alphabet
of cardinality $|k|$. There is an injective homomorphism of
$\Z((t^{-1}))$-modules
\[
 \bigoplus_{n\ge2}\ \bigoplus_{u\in\mathcal W}
        (\Z/n\Z)((t^{-1}))\ \longrightarrow\ \widehat{\MM}_k ,
 \qquad t\ \text{acting by }\LL,
\]
whose image generates an ideal of square zero. In particular this
ideal contains $|k|^{\aleph_0}$ independent copies of each finite
cyclic group.
\end{corollary}
\begin{proof}
The substitution $t=\LL$ is defined since $\LL^{-b}\to0$.
Lifting each coefficient separately gives
$\Z((t^{-1}))/m\Z((t^{-1}))\simeq(\Z/m\Z)((t^{-1}))$.

For each $n$ index the $x_{n,\alpha}$ by nonempty finite words.
Write $u|j$ for the prefix of length $j$ of $u$. Following
\cite[Corollary~12.2 and proofs of Theorems~1.2 and~16.1]{G2}, put
\[
       y_{n,u}=\sum_{j\ge1}\LL^{-j}x_{n,u|j}.
\]
Before multiplication by $P_{m^2}(\LL)$ we transfer products of
three curves. Thus $N_m=3+\deg P_{m^2}$ bounds the dimensions in
$x_{m,w}$ independently of $w$. The series converges and $ny_{n,u}=0$.
Products of two such series vanish by continuity. Send the generator
of the $(n,u)$ summand to $y_{n,u}$.

It remains to prove injectivity. The idea is to isolate a single term
$\LL^{a-j}x_{n,u|j}$ by the choice of the auxiliary curve, and to read
its highest coefficient with one of the tests $d_i$.

Suppose a finite sum $\sum_{m,v}f_{m,v}(\LL)y_{m,v}$ vanishes.
Choose a nonzero $f_{n,u}$ with highest term $ct^a$ modulo $n$.
Lift each nonzero scalar to an integer series with the same highest
exponent. Put $h=n^2$ and $e=1+\deg P_h$, so that $N_n=e+2$. Choose
$j$ large enough to distinguish by their prefixes all words occurring
for this $n$, with $i=a-j+e<0$.

Expand the products before projecting to $\MM_k/F_{\le i}\MM_k$.
A term of scalar exponent $b$ and prefix length $\ell$ is an integer
multiple of $\LL^{b-\ell}x_{m,v|\ell}$. It has virtual dimension at most
$N_m+b-\ell$. Keep just the terms for which
\[
                       N_m+b-\ell>i .
\]
There are finitely many since $b$ is bounded above and $\ell\ge1$.
All the other terms lie in $F_{\le i}\MM_k$, and the whole sum vanishes.
After projection the sum of the terms we kept is therefore zero. In
other words it belongs to $F_{\le i}\MM_k$. Descend this membership to
$\C$ as in the proof of Theorem~\ref{main}.

Choose $C$ for $(h,u|j)$. By \eqref{two-degrees} and \eqref{transfer}
every other pair $(m^2,w)$ contributes zero in every degree. Equality
of prefixes forces $\ell=j$, and our choice of $j$ then singles out
$u$. The terms we kept for $(n,u)$ and $\ell=j$ have $b>i+j-N_n=a-2$,
and $b\le a$. So only $b=a$ and possibly $b=a-1$ remain.
By \eqref{whole},
\[
 D_C(x_{n,u|j})=-12n(1+t)P_h(t)\cl(I).
\]
Now $d_i(\LL^{b-j}x)=d_{i-b+j}(x)$ and $i-b+j=a+e-b$. The test $d_i$
therefore reads degree $e$ for $b=a$ and degree $e+1$ for
$b=a-1$. The polynomial is of degree $e$ with leading coefficient
of order $n$. We obtain $-12nc\cl(I)\ne0$, contrary to
\eqref{continuous}.
\end{proof}

\begin{remark}\label{sap-remark}
Theorem~\ref{main}(3) shows that $\widehat{\MM}_{\C}$ has additive
torsion, contrary to the statement in \cite[p.~2129]{SAP}. The result of
Larsen and Lunts \cite[Proposition~2.7]{LL} cited there gives
torsion-freeness of $\RC/(\LL)$, where our classes vanish. We make no
assertion about the ring of Chow motives.
\end{remark}

\subsection{A second proof of Theorem~\ref{main}}\label{product-proof}
One may let the two groups of translations act on separate surfaces.
The classes so obtained have two more elliptic factors. We show
that these factors contribute free summands to the modules whose
determinants we take.

Use the product formula of Ganz \cite[Theorem~3.1 and \S7]{G2}.
For a $D_p$-torsor with total space $U$, write
\[
 b_p(U)=[U]-\sum_{\ell\subset\F_p^2\ {\rm a\ line}}[U/\ell]
                    +p[U/D_p].
\]
For two such torsors, at different primes $p,q$, the formula is
\[
          P_{p,q}(\LL)b_p(U)b_q(V)=0 .
\]
Here the bases may be different. This follows also by applying
Proposition~\ref{torsor} to the product torsor.

Keep $K,I,p,q$ as in Section~\ref{surfaces}. By Steinitz, the determinant
of $\OO^2\oplus I^i\oplus I^j$ gives the isomorphisms
\begin{equation}\label{steinitz-product}
           A_i\times A_j\simeq E^2\times A_{i+j}
\end{equation}
of \cite[equation~(9)]{G2}. Include these finitely many isomorphisms,
the single-prime quotients and their translation groups in the field
of definition $F_h$ before choosing the auxiliary curves. Define the
additive map $\lambda:B_m\to R_{F_h}$ by $\lambda(s^j)=[E]^2[A_j]$.
By bilinearity, \eqref{steinitz-product} gives
\[
       \Phi(u)\Phi(v)=\lambda(uv)\qquad (u,v\in B_m).
\]
Act at $p$ on $A_j$ and at $q$ on $A_0$. The one-prime calculation gives
\[
 b_p(A_j)=\Phi(s^j B_{p,\epsilon}),\qquad
 b_q(A_0)=\Phi(B_{q,\delta}).
\]
As in \cite[\S8.1, (10)]{G2} for $m=3$, the product formula
and additivity in $s^j$ give
\[
       P_{p,q}(\LL)\lambda(uB_{p,\epsilon}B_{q,\delta})=0
                    \qquad(u\in B_m).
\]
We have obtained the four relations needed in Lemma~\ref{fourth}
without using simultaneous translations on a surface. For $m=12h$
the calculation of \eqref{binom} now gives
\[
       Y'_h=P_{p,q}(\LL)\lambda(z_h),\qquad hY'_h=0 .
\]

We keep the factor $[E]^2$ throughout. The module in degree one on
$E^2\times A_j$ is $\OO^3\oplus I^{-j}$, and its determinant has class
$-j\cl(I)$. Lemma~\ref{separation} with $a=2$ gives the same module
in degree two after taking the product with $C$. Transfer the entire
class $Y'_h[C]$ from $F_hF_0$ to $F_0$ and then extend scalars to $k$.
On the resulting $Z'_{h,\alpha}$ the test $d_{V_C,1}$ reads degree
four. The linear term of $P_{p,q}$ reduces the calculation to degree
two on the fivefold. Higher powers give negative indices there.
We obtain $-12\cl(I)$ at the chosen pair and zero at every other
pair as in \eqref{readout}.

In \eqref{graded} the argument with $d_{V_C,r}$ therefore proves
independence for the $Z'_{h,\alpha}$. Since each $Z'_{h,\alpha}$
belongs to $\LL R_k$, the same least-exponent argument after finite
descent gives independence in the completion. The elements $nZ'_{n^2,\alpha}$ belong to
$J(R_k)$ and satisfy all three assertions of Theorem~\ref{main}.

\begin{remark}\label{fourfold-remark}
At discriminant $-23$ the product relations already give an example of
order three; compare \cite[equation~(10) and Lemma~8.2]{G2}. By
\eqref{opposite}, in the ring $\Z[s]/(s^3-1)$ one has
$s^2(B_{2,+}B_{3,-}-B_{2,-}B_{3,+})=3(1-s)$. Hence the class
$P_{2,3}(\LL)\lambda(1-s)$ is killed by three. Its degree-three
determinant is $\cl(I)$. This gives an element of order
three from a difference of fourfolds.
\end{remark}

\subsection{The finite classes of Ganz}\label{finite-ganz}
We return to the single surface. Let $K=\Q(\sqrt{-23})$, of class
number three, and let $I$ be a nonprincipal ideal of $\OO$, with the
surfaces $A_j$ for $j$ modulo $3$. The primes $2$, $3$ and $29$ split
in $K$, and none of them is of the form $x^2+xy+6y^2$. The prime ideals
above them are therefore nonprincipal, and each lies in the class of
$I$ or of its inverse.

Let $F\subset\C$ be a finite Galois extension of $\Q$ over which the
surfaces $A_j$ are defined and which has the following property. For
each prime ideal $\p$ above $2$, $3$ or $29$ and each $j$, the group
$A_j[\p]$ is constant over $F$, and the quotients of $A_j$ by the
subgroups of $A_j[\p]$ are isomorphic over $F$ to the surfaces given by
\eqref{shift}. Such a field exists by the argument of
Section~\ref{surfaces}. Let $C_i$, $i\ge1$, be elliptic curves over $F$
such that the conjugates of all the $C_i$ are pairwise nonisogenous and
without complex multiplication, as in Section~\ref{general}. Put
\begin{equation}\label{ganzclasses}
 x_i^{\rm G}=\Tr_{F/\Q}\bigl(([A_0]-[A_1])[C_i]\bigr),\qquad
 y_i^{\rm G}=P_{2,3}(\LL)x_i^{\rm G}.
\end{equation}
For the field and the curves of \cite[\S\S8.1 and~9.3]{G2} these are
the two classes of \cite[(13)]{G2}. We use the same notation after
extension to a field $k$ of characteristic zero. Write
$S_k=\MM_k[(\LL^r-1)^{-1}\mid r\ge1]$ for the stack localization. The
map $\MM_k\to\widehat{\MM}_k$ factors through $S_k$, since
$1-\LL^{-r}$ has a geometric series inverse in the completion.

Ganz proves that each family is linearly independent modulo three
in all four rings \cite[Theorem~1.1(c)]{G2}. As he observes in
\cite[\S17.2]{G2}, the determinant leaves multiples of three
undecided. We can compute these multiples using \eqref{difference}.

\begin{lemma}\label{unitideal}
Let $\Sigma\subset\Z[t]$ be the multiplicative set generated by $t$ and
the polynomials $t^r-1$ with $r\ge1$. Then $P_{2,3}$ and $27P_{2,29}$
generate the unit ideal of $\Sigma^{-1}\Z[t]$. Consequently
$P_{2,3}(\LL)$ and $27P_{2,29}(\LL)$ generate the unit ideal of $S_k$.
\end{lemma}
\begin{proof}
A maximal ideal of $\Z[t]$ has finite residue field, in which the image
of $t$ is zero or a root of unity. Every maximal ideal therefore meets
$\Sigma$. The other nonzero primes of $\Z[t]$ are principal. They are
generated by a prime number $\ell$ or by an irreducible polynomial $g$
of positive degree, and $(g)$ meets $\Sigma$ exactly when $g$ is $\pm t$
or, up to sign, a cyclotomic polynomial $\Phi_n$. It suffices to show
that no prime $(\ell)$, and no prime $(g)$ with $g$ irreducible,
different from $\pm t$ and not cyclotomic, contains both polynomials.

Since $P_{2,3}$ is monic it lies in no $(\ell)$. Multiplying out one
checks that
\[
 P_{2,3}=t\,\Phi_1^{26}\Phi_2^{16}\Phi_3^{15}\Phi_4^{4}\Phi_6^{7}
          \Phi_9^{3}\Phi_{10}\Phi_{12}\Phi_{18}\,g_0,
\]
where
\[
 \begin{aligned}
 g_0={}&t^{16}-t^{15}+t^{14}-3t^{13}+t^{12}+2t^{11}-4t^{8}\\
      &{}+2t^{5}+t^{4}-3t^{3}+t^{2}-t+1 .
 \end{aligned}
\]
If $P_{2,3}\in(g)$, then $g$ divides $g_0$. The reductions of $g_0$ and
of $P_{2,29}$ modulo $5$ are coprime in $\F_5[t]$. As $g_0$ is monic, a
common factor of positive degree in $\Z[t]$ would have unit leading
coefficient and would survive reduction modulo $5$. Hence $g$ does not
divide $27P_{2,29}$. The factorization and the greatest common divisor
are exact computations with polynomials of degrees $143$ and $10439$,
and are easily reproduced. The last assertion follows since $\LL$ and
all $\LL^r-1$ are invertible in $S_k$.
\end{proof}

\begin{proposition}\label{ganzorders}
For every field $k$ of characteristic zero the classes $x_i^{\rm G}$
are linearly independent over $\Z$ in $R_k/(\LL)$. Their images in
$S_k$ and $\widehat{\MM}_k$ have order three. The classes $y_i^{\rm G}$
have order three in all four rings $R_k$, $\MM_k$, $S_k$ and
$\widehat{\MM}_k$.
\end{proposition}

\begin{proof}
The one-prime quotients give the simultaneous quotients over $F$.
Indeed, quotient first by $H_2$ and identify the quotient with the
shifted surface. The resulting isogeny is $\OO$-linear, since on the
complex tangent spaces $\OO$ acts by scalars. Its degree is a power of
two. It therefore identifies the $\q$-torsion for either prime ideal
over $q=3$ or $29$. The second quotient is again one of the given
quotients. Thus \eqref{difference} holds in $R_F$ for $m=3$, $p=2$,
$q\in\{3,29\}$ and all choices of signs.

In $B_3$ formula~\eqref{opposite} gives
\[
 s^2\bigl(B_{2,+}B_{q,-}-B_{2,-}B_{q,+}\bigr)=3(q-2)(1-s).
\]
Use $u=s^2$ in \eqref{difference}, subtract the two relations,
multiply by $[C_i]$ and transfer. We obtain
\[
    3y_i^{\rm G}=0,\qquad
    27P_{2,29}(\LL)\,(3x_i^{\rm G})=0.
\]
The first relation says that $P_{2,3}(\LL)$ kills $3x_i^{\rm G}$.
By Lemma~\ref{unitideal} the polynomials $P_{2,3}$ and $27P_{2,29}$
evaluated at $\LL$ generate the unit ideal in $S_k$. Hence
$3x_i^{\rm G}=0$ there and in the completion.

For the lower bounds let $C$ be the complex curve belonging to $C_i$
and the chosen embedding of $F$. By \eqref{two-degrees} and
\eqref{transfer},
\[
 D_C\bigl((x_i^{\rm G})_{\C}\bigr)=(1+t)\cl(I),\qquad
 D_C\bigl((y_i^{\rm G})_{\C}\bigr)=(1+t)P_{2,3}(t)\cl(I),
\]
where $\cl(I)$ has order three. The coefficients of $t^0$ and of $t^1$
are nonzero. By \eqref{continuous} and finite descent, as in the proof
of Theorem~\ref{main}, $x_i^{\rm G}\notin F_{\le0}\MM_k$ and
$y_i^{\rm G}\notin F_{\le1}\MM_k$. Both classes are therefore nonzero
in $\widehat{\MM}_k$, hence in $S_k$, $\MM_k$ and $R_k$. This gives all
the asserted finite orders.

It remains to distinguish the $x_i^{\rm G}$ modulo $(\LL)$. Over
$\C$ send a connected smooth projective variety $X$ to the basis
element indexed by $H^1(X,\Z)$ in the free abelian group on
isomorphism classes of integral Hodge lattices. Add over connected
components. We impose no direct-sum relations on the basis.
Blow-ups and projective bundles preserve $H^1$, so Bittner's
presentation \cite[Theorem~3.1]{B} gives an additive map on $\RC$.
It kills $(\LL)$ by comparison of $X\times\PP^1$ with $X$.

By \eqref{transfer} and the choice of the curves, in the expansion of
the transfers over $\C$ only the two terms $A_0\times C_i$ and
$A_1\times C_i$ at the chosen embedding admit nonzero rational Hodge
maps from $H^1(C_i,\Q)$ to their first cohomology. Their integral Hom
lattices from $H^1(E,\Z)$ have determinants $\OO$ and $I^{-1}$
by \eqref{invlattice}, since $C_i$ is non-CM. Postcomposition by
a Hodge isomorphism would identify these $\OO$-modules. Thus the
positive term gives a basis element occurring just once in the
whole family. A finite relation over $k$ descends as in the proof
of \eqref{graded}.
\end{proof}

In particular the $3x_i^{\rm G}$ generate a free abelian subgroup
of countable rank in the kernel of $R_k\to S_k$. The argument leaves
the order of $x_i^{\rm G}$ in $\MM_k$ open.

\section{Analytic scissors}\label{analytic}

We use the absolute ring of \emph{Analytic Scissors and the
Non-K\"ahler Barcode} \cite{KLLM}. Passage to this ring allows
new scissors relations. To prove that a class still has order $n$,
we need an invariant defined on arbitrary compact complex manifolds.
The formula for $M_{V,i}$ suggests what to keep of their cohomology.
It uses the integral lattice and one filtration on its complexification.

\subsection{The compact presentation}
Fix $\mathcal R\supseteq\mathbb R_{\rm an}$ as in Theorem~\ref{anthm}.
We follow the conventions of \cite[\S2]{KLLM}. We allow parameters
and take reduced products. Spaces are reduced, separated,
finite-dimensional and countable at infinity. For the definability
of finite diagrams of compact analytic spaces see
\cite[Proposition~A.1]{KLLM}.

A basic object is a reduced definable analytic space with a definable
open immersion into a compact reduced definable analytic space, dense
in each irreducible component, with closed definable analytic boundary. The definable
structure on the open space is fixed. The objects of $\AC$ admit a
finite filtration by closed definable analytic subspaces with basic
successive differences \cite[Definitions~2.1 and~2.4]{KLLM}.
Isomorphisms are definable biholomorphisms. In
$\R=K_0^{\rm sc}(\AC)$ the cuts are along reduced closed definable
analytic subspaces and multiplication is induced by Cartesian product.

By the analytic Bittner theorem \cite[Theorem~4.6]{KLLM}, smooth
compact complex manifolds generate $\R$ with disjoint union and the
relations
\begin{equation}\label{analyticbl}
        [\operatorname{Bl}_Z X]-[\PP(N_{Z/X})]=[X]-[Z]
\end{equation}
for smooth closed centres of positive codimension in each component.
Every class $[X]$
is a sum with signs of compact smooth classes of dimension at most
$\dim_{\C} X$. Indeed the formula of that theorem uses smooth basic
strata, their smooth compactifications and intersections of boundary
divisors. This dimension bound will give continuity.

Analytification preserves products and blow-ups on smooth projective
generators. Bittner's theorem \cite[Theorem~3.1]{B} therefore gives
a unital map $\RC\to\R$ taking $\LL$ to $[\PP^1]-1=[\C]$.
In particular the algebraic torsor identities hold in $\R$. All
vector bundles trivialized in the proof of Lemma~\ref{twisted}
were algebraic.

For either $S=\R$ or $S=\R/\Icp$ write $\MM(S)=S[\LL^{-1}]$.
Use the filtration generated in level $d$ by the images of
$[X]\LL^{-b}$ with $b\ge0$ and $\dim_{\C}X-b\le d$.
The ideal $\Icp$ is also generated by the projective-bundle defects
of normal bundles of smooth compact centres \cite[Theorem~14.4]{KLLM}.
The two choices of $S$ will have the same realization.

\subsection{Filtered lattices}\label{filtered}
Let $A$ be the split Grothendieck ring of finite free abelian groups
$H$ with a finite exhaustive separated decreasing filtration $F$
on $H_{\C}$. The additive relations are those of direct sum.
On tensor products use
\[
    F^a(H\otimes H')_{\C}
      =\sum_{p+q=a} F^p H_{\C}\otimes_{\C} F^q H'_{\C}.
\]
Write $T$ for the class of the rank-one lattice with $F^1=\C$ and
$F^2=0$. This is a unit, with inverse the line of jump $-1$.

For a compact complex manifold $M$ take $F^a$ on
$\Hf^r(M)_{\C}$ to be the image in de Rham cohomology of the
subcomplex of forms of holomorphic degree at least $a$. Put
\[
          \Pcal(M)=\sum_{r\ge0}[\Hf^r(M),F]u^r\in A[u].
\]
We keep the cohomological degrees separate. In particular we can
take a determinant in just one degree.

\begin{proposition}\label{analytic-measure}
For either $S$ the rule $[M]\mapsto\Pcal(M)$ defines a unital ring
homomorphism
\[
              \Pcal:S\longrightarrow A[u],\qquad
              \Pcal(\LL)=Tu^2.
\]
It extends continuously to a ring homomorphism
$\widehat{\MM(S)}\to A((u^{-1}))$.
\end{proposition}

\begin{proof}
We first check the integral direct sums \eqref{blow} and \eqref{proj}
with their filtrations. The topological proof of
Proposition~\ref{realization} applies to compact complex manifolds.
The point is to verify the filtration shifts in both directions.

\smallskip
\noindent\emph{Gysin maps.}
Inclusion of forms into currents induces an isomorphism on Dolbeault
cohomology by Serre duality \cite[arXiv version, Example~3]{S}. Thus it is a
quasi-isomorphism on each associated graded complex for $F$.
Descending induction in the exact sequences
\[
        0\longrightarrow F^{a+1}\longrightarrow F^a
          \longrightarrow \gr^a_F\longrightarrow0
\]
gives the same conclusion on every truncation. The two filtrations
on de Rham cohomology agree.

For a proper holomorphic map $g:M^m\to N^n$, pushforward of currents
is given by $(g_*T')(\phi)=T'(g^*\phi)$. It shifts both indices by
$n-m$ \cite[arXiv version, Definition~8]{S}. The equality
\[
           \int_N(g_*\alpha)\wedge\beta=\int_M\alpha\wedge g^*\beta
\]
identifies the map on cohomology with the complexification of integral
Gysin. Pullback on forms preserves $F$, and the hyperplane class
$\xi$ has a closed representative of type $(1,1)$. It follows that
the inclusions of the $\ell$th summands of \eqref{blow} and \eqref{proj}
raise the filtration by $\ell$.

\smallskip
\noindent\emph{The inverses.}
For the projectivization $\pi:D\to Z$ of any holomorphic bundle of
rank $c$ on a smooth compact base, write
$\eta=\sum_{\ell=0}^{c-1}\xi^\ell\pi^* b_\ell$.
Recover $b_\ell$ in descending order by
\begin{equation}\label{descending}
 b_\ell=\pi_*\left(\xi^{c-1-\ell}
       \left(\eta-\sum_{v>\ell}\xi^v\pi^*b_v\right)\right).
\end{equation}
Indeed $\pi_*\xi^{c-1}=1$ and lower powers have zero pushforward.
Higher powers can have nonzero pushforward, which accounts for the
subtraction. If $\eta\in F^a$, induction gives $b_\ell\in F^{a-\ell}$.

For $\gamma=f^*a+\sum_{\ell=1}^{c-1}
j_*(\xi^{\ell-1}\pi^* b_\ell)$ in \eqref{blow}, write $\iota:Z\to X$
for the inclusion. Then
\[
 f_*\gamma=a,\qquad
 -j^*\gamma=-\pi^*\iota^*a+\sum_{\ell=1}^{c-1}\xi^\ell\pi^*b_\ell .
\]
The first equality uses $f_*j_*=\iota_*\pi_*$, the second the normal
line $\OO_D(-1)$. Apply \eqref{descending} down to $\ell=1$.
The constant term plays no part. These are integral inverses with
the required shifts after passage to free quotients.

Thus the exceptional summands cancel in \eqref{analyticbl}, and
disjoint unions give sums. The compact presentation gives an additive
map on $\R$. For a bundle $B$ of rank $c$ on $X$ we have also proved
\begin{equation}\label{bundle-value}
       \Pcal(\PP(B))=\sum_{\ell=0}^{c-1}(Tu^2)^\ell\Pcal(X).
\end{equation}

\smallskip
\noindent\emph{Products.}
On connected compact manifolds $M,N$ the exterior product induces
an integral isomorphism
\[
 \bigoplus_{a+b=r}\Hf^a(M)\otimes_{\Z}\Hf^b(N)
             \longrightarrow\Hf^r(M\times N).
\]
To check the index, choose integral bases on the two factors and
Poincar\'e-dual bases in complementary degrees. Their products pair
by a signed permutation matrix and so span a direct summand of the
free quotient. Rational K\"unneth gives full rank.

This map respects the tensor product filtration. Dolbeault K\"unneth
identifies the tensor product of the first Fr\"olicher pages with
the first page of the product \cite[Theorem~8.1]{KLLM}. The product
rule for the differential and K\"unneth over $\C$ give the same
identification on each successive page. On the stable page this is
the associated graded of exterior product, since it is induced by
multiplication of filtered cocycles. Splitting the filtrations over $\C$
identifies $\gr_F(H\otimes H')$ with $\gr_F H\otimes\gr_F H'$
for the filtered complex vector spaces in question. Since the
filtrations are finite, the inverse is filtered as well. This proves
multiplicativity.

The point gives the unit. By \eqref{bundle-value} for $\PP^1$ we have
$\Pcal(\LL)=Tu^2$, and the same formula now shows that $\Pcal$ kills
the ideal $\Icp$.

Give $A((u^{-1}))$ the complete separated topology with
neighbourhoods $u^{-N}A[[u^{-1}]]$ of zero. The element $Tu^2$ is
invertible in this ring. The dimension bound on compact generators shows that $F_{\le d}$
maps to series of upper degree at most $2d$. This proves the
asserted continuous extension.
\end{proof}

\subsection{Proof of Theorem~\ref{anthm}}
The determinant of Section~\ref{determinant} is obtained from
$\Pcal$ by taking a coefficient. For an integral source $V$ of
weight $b$ as there, let $\partial_V:A\to\Cl(\OO)$ be the additive
map
\[
 [H,F]\longmapsto
        \cl\bigl(\det_{\OO}\Hom_F(V,H)\bigr),
\]
where the homomorphisms are integral and their complexifications
preserve the filtrations. The projectivity argument following
\eqref{det} uses only the action on $V$. On either completed ring put
\begin{equation}\label{analytic-extraction}
       d_{V,i}(x)=\partial_V\bigl(T^{-i}[u^{b+2i}]\Pcal(x)\bigr).
\end{equation}
On smooth projective generators this agrees with \eqref{hom}--\eqref{det}.
Multiplication by $T^{-i}$ shifts $F^a$ to $F^{a+i}$. The maps
satisfy \eqref{shift-real} and, for $b=2$, \eqref{continuous}.

Take $V=V_C$. On $S$ the only negative index with a possible target
is $i=-1$. On each connected compact generator this target is
$H^0(-)(-1)$, a Tate line. A rational filtered map to it is a Hodge
map, and the elliptic pairing gives
\[
 \Hom_{\rm HS}(U_{\Q}\otimes W_{C,\Q},\Q(-1))
     \simeq\Hom_{\rm HS}(U_{\Q},W_{C,\Q})=0
\]
since a CM and a non-CM elliptic curve cannot be isogenous. This
proves $d_{V_C,r}(\LL^{r+1}S)=0$ for every $r\ge1$.

Write $x_{n,\alpha}$ also for the analytic image. The upper bounds
on the orders and the zero products pass through analytification.
For the curve chosen for $(n^2,\alpha)$,
\[
      d_{V_C,r}(\LL^{r-1}x_{n,\alpha})=-12n\cl(I)
\]
has order $n$ by \eqref{readout} and \eqref{finalclasses}. The same
map vanishes on the other pairs. In any integral relation modulo
$\LL^{r+1}S$ the coefficient of $\LL^{r-1}x_{n,\alpha}$ must therefore
be divisible by $n$. This proves parts~(1) and~(2).

For a finite Laurent sum in the completion take the least exponent
$a$ with a nonzero coefficient and choose $C$ for one such coefficient.
Write $x_{m,\gamma}=\LL w$ with $w\in S$. For $b>a$ we have
$d_{V_C,a+1}(\LL^b x_{m,\gamma})=d_{V_C,a-b}(w)=0$. The term chosen gives
a nonzero multiple of the indicated class of order $n$. This proves
part~(3) and completes the proof of Theorem~\ref{anthm}.\qed

\begin{corollary}\label{analytic-series}
Corollary~\ref{infinite} holds in both analytic completions with
$|\C|$ letters.
\end{corollary}
\begin{proof}
Analytification preserves the dimension bound on the terms of each
series. Formula~\eqref{whole} holds coefficient by coefficient by
\eqref{analytic-extraction}. The highest-coefficient argument of
Corollary~\ref{infinite} now applies directly.
\end{proof}

\subsection{The locality question}
For the two integers $3$ and $-2$, one can dispense with the
auxiliary curves. In fact the two examples in Section~\ref{examples}
give a little more.

\begin{proposition}\label{connected}
Let $M$ be a nonempty connected compact complex manifold.
In either analytic ring $S$, the products $[M]x_2$ and $[M]x_3$ for the
classes of Section~\ref{examples} have orders two and three,
respectively, even modulo $\LL^2 S$. Moreover, Theorem~\ref{anthm}
and Corollary~\ref{analytic-series} still hold when every
$x_{n,\alpha}$ is replaced by $[M]x_{n,\alpha}$.
\end{proposition}
\begin{proof}
Let $d=\dim_{\C}M$. The two ends of $\Pcal(M)$ are
\[
 [u^0]\Pcal(M)=1,\qquad [u^{2d}]\Pcal(M)=T^d.
\]
The first equality uses connectedness. For the second, the orientation
class generates top integral cohomology, and a volume form of type
$(d,d)$ spans its complexification.

Suppose $[M]z=\LL^{r+1}v$ with $z,v\in S$. Write $Z_j=[u^j]\Pcal(z)$.
Since $\Pcal(M)\Pcal(z)=(Tu^2)^{r+1}\Pcal(v)$, comparison of
coefficients starting at degree zero gives
\[
       Z_j=0\quad(0\le j<2r+2),\qquad
       Z_{2r+2}=T^{r+1}[u^0]\Pcal(v).
\]
For $r=1$ and $z=cx_i$ with $i=2,3$, take $V=H^1(E,\Z)$ for the
corresponding example. Then $Z_3=0$ gives
$c\,d_{V,1}(x_i)=0$. The values in Section~\ref{examples} have
orders two and three, respectively.

For the full family take $z$ to be an integral combination of
$\LL^{r-1}x_{n,\alpha}$. Applying $\partial_{V_C}$ to
$T^{-r}Z_{2r+2}$ gives zero, since $[u^0]\Pcal(v)$ is an integer
multiple of the unit and $\partial_{V_C}(T)=0$. This gives the
same divisibilities as in Theorem~\ref{anthm}. The upper bounds on
orders and the zero products persist under multiplication by $[M]$.

In the completion let $H$ be the realization of a sum before
multiplication by $[M]$. If $H$ has highest term $a u^s$ with
$a\ne0$, then $\Pcal(M)H$ has highest term $T^da u^{s+2d}$, since
$T$ is a unit. Thus a relation after multiplication forces $H=0$.
The proofs for finite Laurent sums and for the series of
Corollary~\ref{analytic-series} use only this vanishing.
\end{proof}

Taking $M$ to be a point answers \cite[Remark~24.2]{KLLM} in the
negative.
On $\langle x_2,x_3\rangle\simeq\Z/6\Z$ the integers $3$ and $-2$
act as the projections onto the two summands.

\subsection{The barcode after completion}\label{barcode-end}
Write $\mathcal B^+=R_1^+$ for the effective double-complex ring
of \cite[\S7]{KLLM}. Its additive basis consists of zigzags in the
first quadrant, with their bidegrees. The motivic barcode
$\mu_{\rm bar}$ sends $\LL$ to the dot $\tau$ in bidegree $(1,1)$.
The compact projective-bundle formula gives a map
$\mu_{\rm bar}:S\to\mathcal B^+$ for either choice of $S$
\cite[Theorems~7.4, 8.2 and~9.1]{KLLM}.

Multiplication by $\tau$ translates a zigzag by $(1,1)$. After
inverting $\tau$ we obtain $\mathcal B=\mathcal B^+[\tau^{-1}]$
with basis the zigzags in all integral bidegrees
\cite[Theorem~7.7]{KLLM}. Let $G_{\le d}$ be the subgroup spanned by
zigzags all of whose vertices $(p,q)$ satisfy $p,q\le d$. Put
\[
       \widehat{\mathcal B}
        =\varprojlim_{N\to\infty}\mathcal B/G_{\le -N}
\]
as an inverse limit of additive groups.

\begin{proposition}\label{completedbarcode}
The barcode extends uniquely to a continuous ring homomorphism
\[
             \widehat{\MM(S)}\longrightarrow\widehat{\mathcal B}.
\]
The target is torsion-free. The barcode therefore vanishes on all
additive torsion in $S$ and in its completed localization.
\end{proposition}
\begin{proof}
Tensor products add the bounds on the two coordinates. Decomposing
into indecomposables and discarding squares cannot enlarge the
support. Thus $G_{\le d}G_{\le e}\subseteq G_{\le d+e}$.
Every Cauchy sequence has a common upper bound by comparison with
one late term, so multiplication extends continuously as in
Section~\ref{completion}.

On a compact complex manifold of dimension $a$ the double complex
of forms is supported in $[0,a]^2$. The dimension bound in the
compact presentation gives the same square for the barcode of
any $X$ of dimension $a$. Multiplication by $\tau^{-b}$ shifts the
square by $(-b,-b)$. Consequently the localized barcode sends
$F_{\le d}$ into $G_{\le d}$ and extends by continuity.
Each quotient in the inverse limit is free on the complementary
basis elements. The limit is a subgroup of their product and is
therefore torsion-free.
\end{proof}

For $s\ge1$ the map $S/\LL^s S\to\mathcal B^+/(\tau^s)$
also kills additive torsion. The target is free on the effective
zigzags having a vertex $(p,q)$ with $p<s$ or $q<s$.

The classes $\Theta_{\rm an}$ and $\beta$ of
\cite[Corollary~15.5 and Proposition~22.1]{KLLM} satisfy
$\LL\Theta_{\rm an}=0$ and $(\LL-1)\beta=0$. Both have zero image
under $\Pcal$. Indeed for any monic $Q$, multiplication by $Q(Tu^2)$
on $A[u]$ is injective since its leading coefficient is a unit.
In fact $\beta$ is a difference of two compact projective-bundle
defects \cite[proof of Proposition~22.1]{KLLM}. It already vanishes
in $\R/\Icp$. Its vanishing in $\R$ remains undecided here.

For $x_{n,\alpha}$ the barcode vanishes, yet a single coefficient
of $\Pcal$ gives the exact order. With $C$ chosen for $(n^2,\alpha)$,
\[
 \partial_{V_C}\bigl(T^{-1}[u^4]\Pcal(x_{n,\alpha})\bigr)
             =-12n\cl(I).
\]
The right hand side has order $n$. Since $nx_{n,\alpha}=0$, the
coefficient of $u^4$ itself has order $n$.

\section*{Acknowledgements}
Ernesto Lupercio's contribution was carried out almost entirely during a
sabbatical from Cinvestav at ICMS, and he is grateful for this leave.
Enrique Becerra thanks the Institute for the Mathematical Sciences of the
Americas at the University of Miami for its hospitality while much of his
work on this paper was completed. Ernesto Lupercio thanks Ludmil Katzarkov,
Kyoung-Seog Lee and Laurent Meersseman for helpful conversations.

\section*{AI Declaration}
The ideas of this paper are our own, in particular the single-surface
construction, the fourth-difference argument and the extension to
arbitrary fields. OpenAI's ChatGPT and Codex were used as assistants:
to locate sources, to work out a few details of the arguments, to
revise the manuscript, and to carry out separate checks of the proofs.
Anthropic's Claude (models Fable~5.2 and Opus~5.6) was used to audit the
proofs and the references, to carry out the computations for
Lemma~\ref{unitideal}, and to do the final
revision of the text. We take full
responsibility for the content.


\begin{thebibliography}{KLLM}
\bibitem[B]{B} F.~Bittner, \emph{The universal Euler characteristic for varieties of characteristic zero}, Compos. Math. \textbf{140} (2004), 1011--1032.
\bibitem[Bo]{Bo} L.~A. Borisov, \emph{The class of the affine line is a zero divisor in the Grothendieck ring}, J. Algebraic Geom. \textbf{27} (2018), 203--209.
\bibitem[D]{D} Dominik, \emph{Does the Grothendieck ring of varieties contain torsion?}, \href{https://mathoverflow.net/questions/225599}{MathOverflow question 225599}, 8 December 2015, with an answer by D.~Litt.
\bibitem[E]{E} A.~I. Efimov, \emph{Some remarks on L-equivalence of algebraic varieties}, Selecta Math. (N.S.) \textbf{24} (2018), no.~4, 3753--3762. \href{https://arxiv.org/abs/1707.08997}{arXiv:1707.08997}.
\bibitem[EGA]{EGA} A.~Grothendieck, \emph{\'El\'ements de g\'eom\'etrie alg\'ebrique IV. \'Etude locale des sch\'emas et des morphismes de sch\'emas, Troisi\`eme partie}, Inst. Hautes \'Etudes Sci. Publ. Math. \textbf{28} (1966), 5--255.
\bibitem[Ek]{Ek} T.~Ekedahl, \emph{The Grothendieck group of algebraic stacks}, \href{https://arxiv.org/abs/0903.3143}{arXiv:0903.3143}.
\bibitem[G1]{G1} D.~Ganz, \emph{The Grothendieck ring of varieties is not reduced in characteristic zero}, \href{https://hexagonmath.org/2612.01162v1}{Hexagon 2612.01162v1}, 11 December 2026.
\bibitem[G2]{G2} D.~Ganz, \emph{Square-zero classes of infinite order in the dimension completion of the Grothendieck ring of varieties}, \href{https://hexagonmath.org/2612.05881v1}{Hexagon 2612.05881v1}, 22 December 2026.
\bibitem[KLLM]{KLLM} L.~Katzarkov, K.-S.~Lee, E.~Lupercio and L.~Meersseman,
\emph{Analytic scissors and the non-K\"ahler barcode},
\href{https://arxiv.org/abs/2612.21085v1}{arXiv:2612.21085v1} (2026).
\bibitem[LL]{LL} M.~Larsen and V.~A. Lunts, \emph{Motivic measures and stable birational geometry}, Mosc. Math. J. \textbf{3} (2003), 85--95.
\bibitem[LSZ]{LSZ} H.-Y.~Lin, E.~Shinder and S.~Zimmermann, \emph{Factorization centers in dimension 2 and the Grothendieck ring of varieties}, Algebr. Geom. \textbf{10} (2023), no.~6, 666--693.
\bibitem[P]{P} B.~Poonen, \emph{The Grothendieck ring of varieties is not a domain}, Math. Res. Lett. \textbf{9} (2002), 493--497.
\bibitem[Ro]{Ro} K.~R\"okaeus, \emph{The class of a torus in the Grothendieck ring of varieties}, Amer. J. Math. \textbf{133} (2011), no.~4, 939--967.
\bibitem[SAP]{SAP} D.~Sanchez, D.~Alfaya and J.~Pizarroso, \emph{Motives meet SymPy: studying $\lambda$-ring expressions in Python}, Electron. Res. Arch. \textbf{33} (2025), no.~4, 2118--2147. \href{https://doi.org/10.3934/era.2025093}{doi:10.3934/era.2025093}.
\bibitem[Si]{Sil} J.~H. Silverman, \emph{Advanced Topics in the Arithmetic of Elliptic Curves}, Graduate Texts in Mathematics 151, Springer, 1994.
\bibitem[S]{S} J.~Stelzig, \emph{The double complex of a blow-up}, Int. Math. Res. Not. IMRN (2021), no.~14, 10731--10744. \href{https://doi.org/10.1093/imrn/rnz139}{doi:10.1093/imrn/rnz139}. \href{https://arxiv.org/abs/1808.02882}{arXiv:1808.02882}.
\bibitem[V]{V} C.~Voisin, \emph{Hodge theory and complex algebraic geometry I}, Cambridge Studies in Advanced Mathematics 76, Cambridge University Press, 2002.
\bibitem[Y]{Y} Y.~Yamamoto, \emph{On unramified Galois extensions of quadratic number fields}, Osaka J. Math. \textbf{7} (1970), 57--76. \href{https://doi.org/10.18910/10165}{doi:10.18910/10165}.

\end{thebibliography}
\end{document}